\documentclass[12pt]{article}

\usepackage[T1]{fontenc}
\usepackage[a4paper,margin=2.5cm]{geometry}
\usepackage{amsmath,amsthm}
\usepackage{graphicx}
\usepackage{subcaption}
\usepackage[hidelinks]{hyperref}

\newtheorem{rem}{Remark}

\title{Building monostable Platonic solids}

\author{Gerg\H{o} Alm\'adi and G\'abor Domokos\\[1.5ex]
\small Department of Morphology and Geometric Modeling and\\
\small HUN-REN-BME Morphodynamics Research Group,\\
\small Budapest University of Technology and Economics,\\
\small M\H{u}egyetem rkp.\ 3, 1111 Budapest, Hungary}
\date{}

\begin{document}

\maketitle

\begin{abstract}
In this paper we describe what we believe to be the first working models of two monostable Platonic solids, namely the regular octahedron and icosahedron. If supported on a horizontal plane, they would only rest in a stable position on one of their faces. If positioned on any other face, they would tip to arrive at the stable face. We show the tipping graphs representing the controlled movement of the structures and attach slow-motion videos of the models moving along the trajectories defined by the tipping graphs.
\end{abstract}


\section{Background and motivation}\label{sec:mot}
If an object under gravity, supported on a horizontal plane can self-right from \emph{any} initial position to the \emph{same} final, stable balance position then we call the object \emph{monostable}. Such objects are familiar as weeble toys.

\subsection{Monostability}
Monostability is a significant property from the engineering point of view: monostable objects can spontaneously self-right and thus achieve a desired position without any added energy. There are many types of geometric shapes where monostability can be investigated, however, from the perspective of engineering, convex polyhedra are the most relevant class: since indentations never make contact with the supporting plane, the geometry of rolling is not determined by the actual boundary of the object but the convex hull of the boundary. For many engineering structures the convex hulls are closely approximated by convex polyhedra.

While monostability is a desirable property for many engineering structures (e.g.\ planetary landers), finding the suitable combination of geometry and material distribution is often difficult. Here we argue that the mathematical interpretation of the problem helps to organize, understand and ultimately overcome these difficulties.

\subsection{Defining features of a convex polyhedron}
A physical convex polyhedron has two main defining features:
\begin{enumerate}
    \item Material density. We denote it by $\rho(x)$, with $x$ being a point in the interior. We also use the extrema of the density: maximum and minimum $\rho_{max}, \rho_{min}$ and the density ratio $\mu=\rho_{max}/\rho_{min}$.
    \item Geometry. Here we distinguish between two levels of information:
    \begin{enumerate}
        \item Topology, represented by the graph defined by the polyhedron's edges and vertices.
        \item Metric shape, represented, beyond the topological information, by the lengths of the edges, angles between the edges and dihedral angles between the faces.
    \end{enumerate}
\end{enumerate}

\begin{figure}[p]
    \centering
    \includegraphics[width=\linewidth]{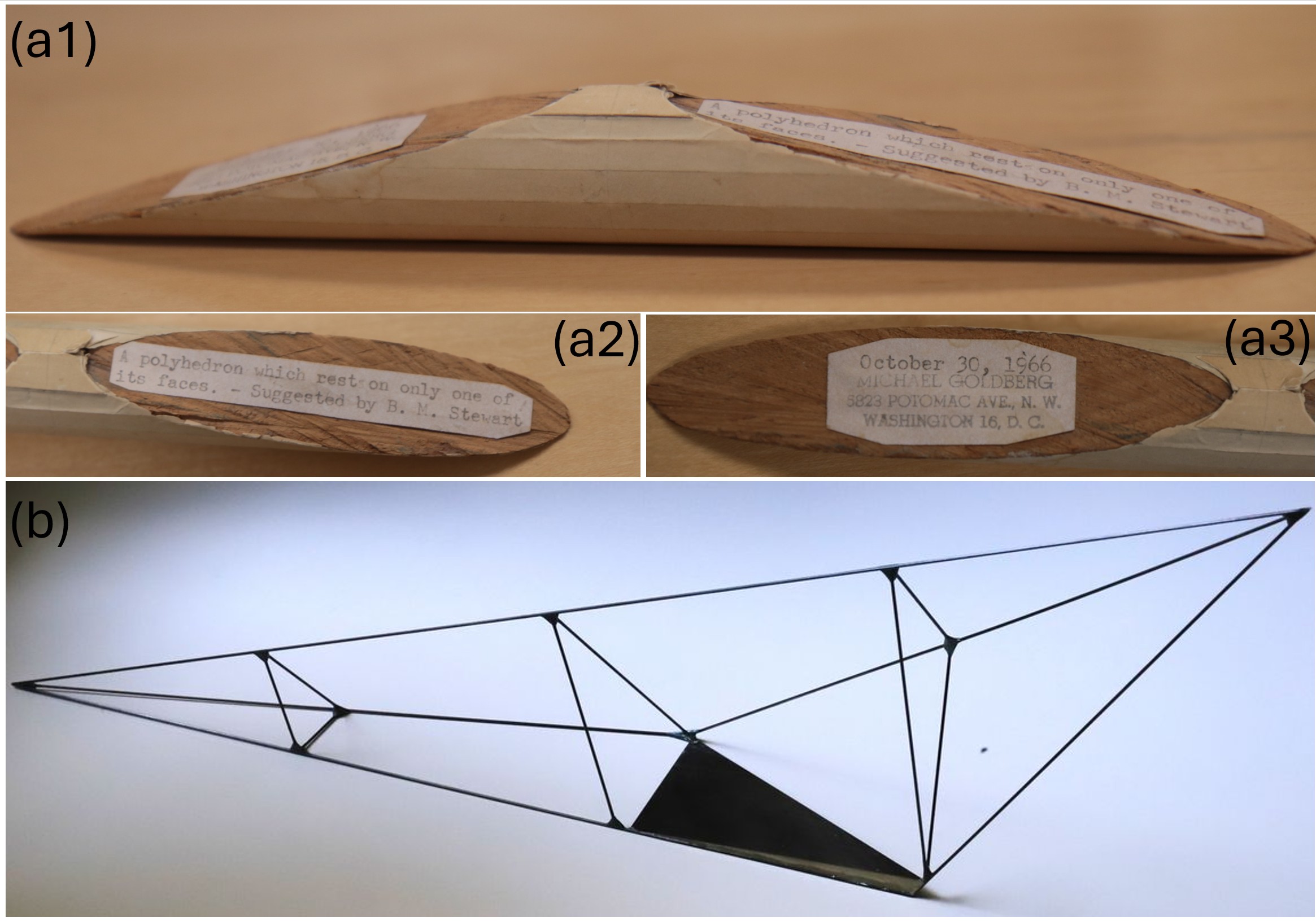}
    \caption{Historical physical models. (a1) The first known physical model of a homogeneous monostable polyhedron, F=21 faces V=38 vertices. Dated October 30th 1966, on permanent exhibit at the mathematical library, Cornell University. (a2) Inscription stating that the shape was suggested by Bonnie M. Stewart. (a3) Inscription stating the date and the name of coauthor Michael Goldberg. (b) The first known physical model of a monostable tetrahedron, the Bille \cite{Almadi2026}, in the collection of ETH Z\"urich.}
    \label{fig:models}
\end{figure}

Designing a monostable version of a given engineering structure is a complex task: one seeks to adjust simultaneously both material density $\rho(x)$ and the geometric shape parameters. However, in an engineering problem both features may be highly constrained: material distribution is partly defined by structural elements, geometry is partly defined by the complexity of the convex hull and by functional design.

\subsection{Constrained problems related to monostability}
To stake out a possible path towards a general algorithm, we regard two types of problems, related to the cases when one of the defining properties is constrained. To obtain a comparison, we first define these problems for \emph{polytopes} and then we comment separately on the two-dimensional case for polygons and the three-dimensional case for polyhedra.
\begin{enumerate}
    \item Constrained material density. We regard homogeneous polytopes with $\rho(x)\equiv1$ as the simplest density distribution. We ask what is the minimal number of faces (edges, vertices) needed to achieve monostability? Can monostability be achieved either computationally or also physically?
    \item Constrained geometry. Here we distinguish between two levels of constraints:
    \begin{enumerate}
        \item Constrained topology. We regard the simplest topology, i.e.\ we regard a simplex: can monostability be achieved computationally and physically? What is the corresponding minimal density ratio $\mu^{\star}$?
        \item Constrained topology + constrained metric shape. We regard polytopes, defined by the smallest amount of metric information and associated with the strictest symmetry condition, \emph{flag transitivity,} and we ask: Can monostability be achieved either computationally or also physically? What is the corresponding minimal density ratio $\mu^{\star}$?
    \end{enumerate}
\end{enumerate}
These constrained questions emerge in two and three dimensions in a radically different fashion.

\subsubsection{Two dimensions: convex polygons}
Strikingly, in two dimensions none of the listed constrained problems have a solution. In particular, it is known that no homogeneous polygon can be monostable \cite{Balancing}. It is also known that, regardless of material distribution, no triangle can be monostable and it is easy to show that the same holds for any regular polygon.

\subsubsection{Three dimensions: convex polyhedra}
The three-dimensional case is fundamentally different: all three constrained problems are interesting, some have been partially resolved, many open questions remain. As we will discuss, homogeneous monostable polyhedra do exist, have been demonstrated physically, however, the minimal number of faces is still unknown. Monostable simplices (tetrahedra) do exist and have been demonstrated physically.
There are regular polyhedra which can not be made monostable, for example the cube and the tetrahedron. However, for the remaining 3, existence was demonstrated \cite{Dawson1999} and in the current manuscript we discuss the geometric and physical designs.

Henceforth we concentrate solely on the three dimensional case.

\subsection{Solution levels}
The history of these problems illustrates that the challenge is at the interface between geometry and engineering. In some cases the geometric solution enjoyed wide publicity while the physical model remained relatively unknown but the opposite scenario can also be observed.
Each of the problems can be solved at three levels:
\begin{enumerate}
    \renewcommand{\labelenumi}{\Alph{enumi}.}
    \item Existence level: demonstrating that, in principle, a mathematical solution exists.
    \item Geometric level: Producing a definite geometric design which realizes the solution.
    \item Physical level: building the physical model.
\end{enumerate}

\begin{table}[ht]
\centering
\resizebox{\textwidth}{!}{
\begin{tabular}{|l||c|c|c|}
\hline
 Solution level $\to$ & A (existence) & B (geometric)  & C (physical)  \\
\hline
Constraint/problem type $\downarrow$ & & & \\
\hline
\hline
1 (constrained density) & Conway and Guy question \cite{Conway1} & Conway and Guy 1969 \cite{Conway2} & Stewart  and Goldberg 1966 \\
\hline
2(a) (constrained topology) & Conway conjecture 1984 & Alm\'adi et al.\ 2024 \cite{Almadi2024} & Bille (Alm\'adi et al.\ 2025) \cite{Almadi2026} \\
\hline
2(b) (fully constrained shape)& Dawson and Finbow 1999 \cite{Dawson1999} & Current manuscript  & Current manuscript \\
\hline
\end{tabular}
}
\caption{Summary of results related to problems 1, 2(a) and 2(b), at levels A (existence proof), B (geometric construction), C (physical model).}
\label{tab:1}
\end{table}

Results related to the three problem types (1,2a,2b) and three levels of solution (A,B,C) can be represented in a 3x3 matrix, see Table \ref{tab:1}. Below we briefly comment on these results.

Problem 1 about homogeneous polyhedra has been proposed by Conway and Guy in 1966 \cite{Conway1}. In the same year, Bonnie M. Stewart suggested a homogeneous, monostable polyhedron with 21 faces and 38 vertices and Michael Goldberg built the model (see Figure \ref{fig:models}(a1,a2,a3)). Although the physical model is on display at Cornell University, its existence remained largely obscure for the scientific community. Three years later, Conway and Guy suggested a very elegant solution to the problem \cite{Conway2} with 19 faces and 34 vertices and also proved that in this family it represents the optimal solution. The Conway-Guy construction is widely known and in the past 60 years it served as the starting point for many related constructions (for more references see \cite{Balancing}). While the Conway-Guy construction is reminiscent of the Stewart-Goldberg polyhedron, it is not clear whether the physical model inspired the geometric theory or not.

Problem 2(a) about constrained topology is related to a conjecture offered by Conway in 1984, stating monostable tetrahedra may exist. The problem was computationally resolved in 2024 \cite{Almadi2024} and a physical model was built in 2025 \cite{Almadi2026} with density ratio $\mu^{\star}=2074.3$.

Problem 2(b) about fully constrained geometry was addressed by Dawson and Finbow \cite{Dawson1999} who found that 2 of the 5 Platonic solids, the regular tetrahedron and the cube, can not be made monostable by any material density distribution while for the remaining 3 (the octahedron, the icosahedron and the dodecahedron) such a material distribution has to exist. The authors deemed it physically impossible to build such an object. The latter claim was later reiterated in \cite{Letter2000}.

\section{The main result}
In this manuscript we describe the $C$-level solution of problem 2(b): we demonstrate the physical models of two monostable Platonic solids, the octahedron and the icosahedron with respective density ratios $\mu^{\star}_{octahedron}=4128$, $\mu^{\star}_{icosahedron}=442$. We give full geometric and construction details on these two models, see Figure \ref{fig:axonometries}.
In Section \ref{sec:graph} we describe and illustrate their rolling sequences under heavy damping \cite{video_octa, video_icosa}. 

\section{Building the models}\label{sec:bille}

\subsection{Geometric description}

As noted above, a convex polyhedron supported on a horizontal surface is called monostable if it is standing stable only on one face.
Alternatively, we can also say it is not \emph{tipping away} from that face. The definition of stable equilibrium \cite{Balancing} requires that a face contains the vertical projection of the centre of mass in its interior. This implies that tipping can only occur from a face if it has an obtuse dihedral angle on at least one of its edges \cite{Almadi2024}. Considering the 5 Platonic solids we can immediately conclude that the regular tetrahedron and the regular cube (hexahedron) are stable on all of their faces with an arbitrary density distribution $\rho(x)$ since none of their dihedral angles are obtuse.

The remaining 3 Platonic solids - the octahedron, the dodecahedron and the icosahedron - have obtuse dihedral angles. This means that for every face one can find a centre of mass such that the given face will not carry a stable equilibrium and, consequently, the polyhedron will tip away from the given face. The question is whether there exists a centre of mass for each of these 3 polyhedra which will make all but one face unstable. This question was answered in the affirmative by Dawson and Finbow \cite{Dawson1999} (cf.\ Table \ref{tab:1}, row 2(b), column A.)

However, the physical realisation of such an object (i.e.\ a monostable regular solid) was believed to be impossible \cite{Dawson1999,Letter2000}. This intuition was justified, because it was obvious that for monostability the centre of mass had to be extremely close to the boundary of the polyhedron.

Table \ref{tab:1} summarizes the problem types related to monostable polyhedra and also classifies the levels of solutions. An $A$-level existence proof can, at best, specify a desirable location $c$ for the centre of mass such that the resulting structure is monostable. In order to move to a $B$-level geometric construction, one needs to define an explicit density function $\rho(x)$ which results in $c$ as the centre of mass. From the engineering point of view, one possible qualitative measure of a density distribution is the related density ratio $\mu$: if $\mu=1$ then we have material homogeneity and the structure can be built. The larger the value of $\mu$, the larger the fluctuation in material density, the more difficult is to construct the physical model. So it is natural to ask what is the minimal value $\mu^{\star}$ and what kind of construction is it associated with.

In \cite{Almadi2026} we fully solved this problem for convex bodies, for additional details see \cite{WCB}. For any given desired location $c$ of the centre of mass, the density distribution with the smallest possible value $\mu=\mu^{\star}$ of the density ratio is defined as a \emph{binary distribution} composed of one heavy and one light part of the body, separated by a unique planar interface containing $c$. We also gave an algorithm to compute, for any convex body and any desired location $c$, both the orientation of the interface as well as the corresponding (minimal) density ratio $\mu^{\star}$.

\begin{figure}[p]
    \centering
    \begin{subfigure}{0.48\textwidth}
        \centering
        \includegraphics[height=5cm]{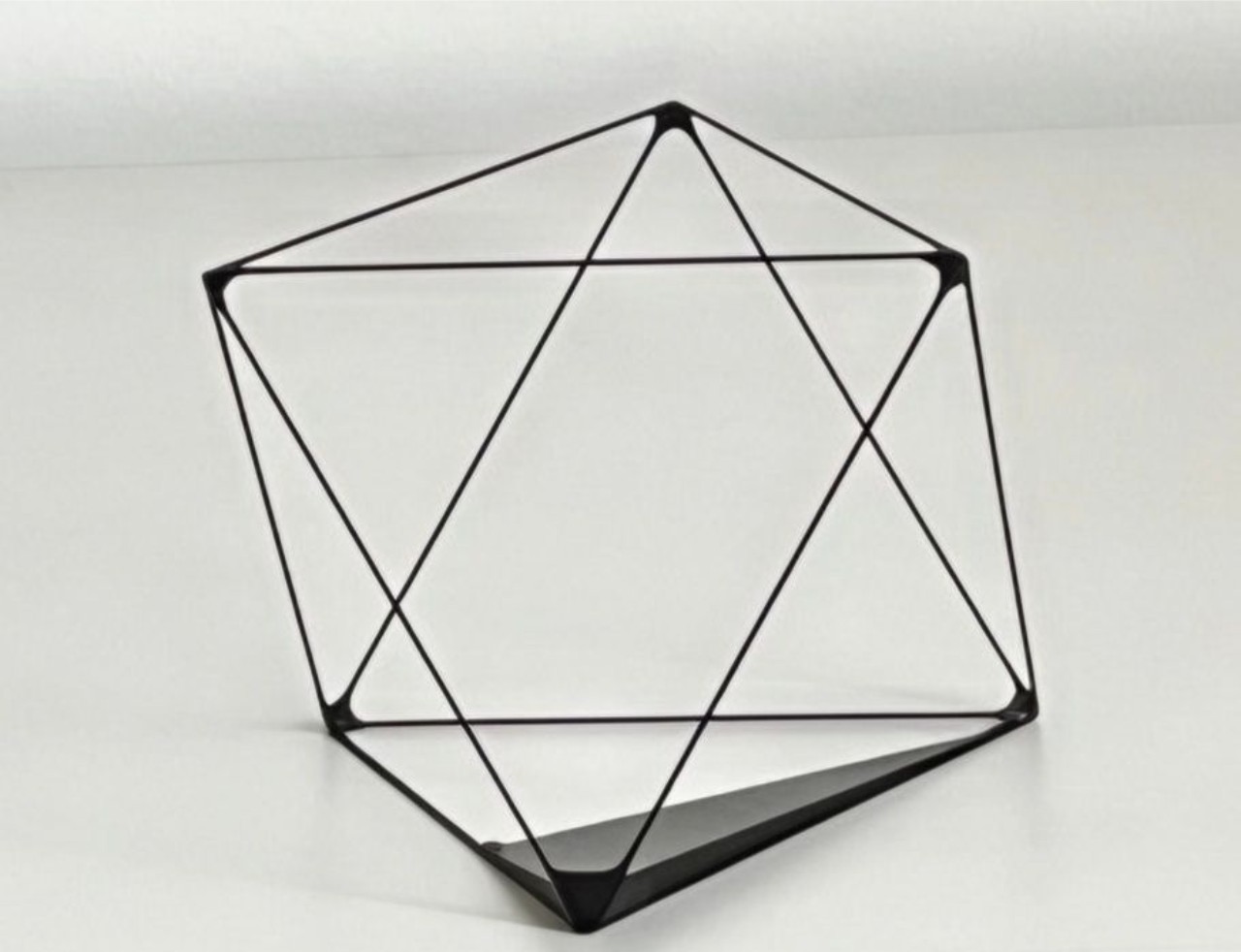}
        \caption{}
        \label{fig:octa_picture}
    \end{subfigure}
    \hfill
    \begin{subfigure}{0.48\textwidth}
        \centering
        \includegraphics[height=5cm]{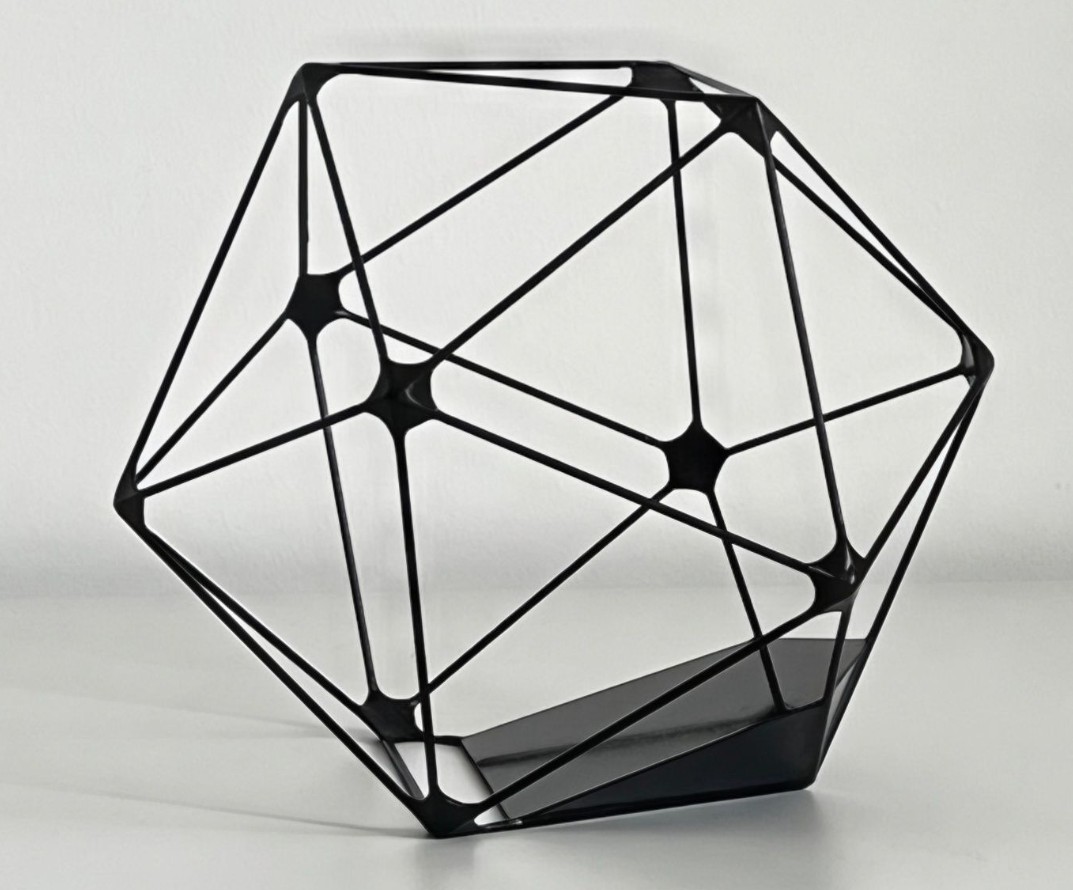}
        \caption{}
        \label{fig:icosa_picture}
    \end{subfigure}

    \vspace{0.1cm}

    \begin{subfigure}{0.48\textwidth}
        \centering
        \includegraphics[height=7cm]{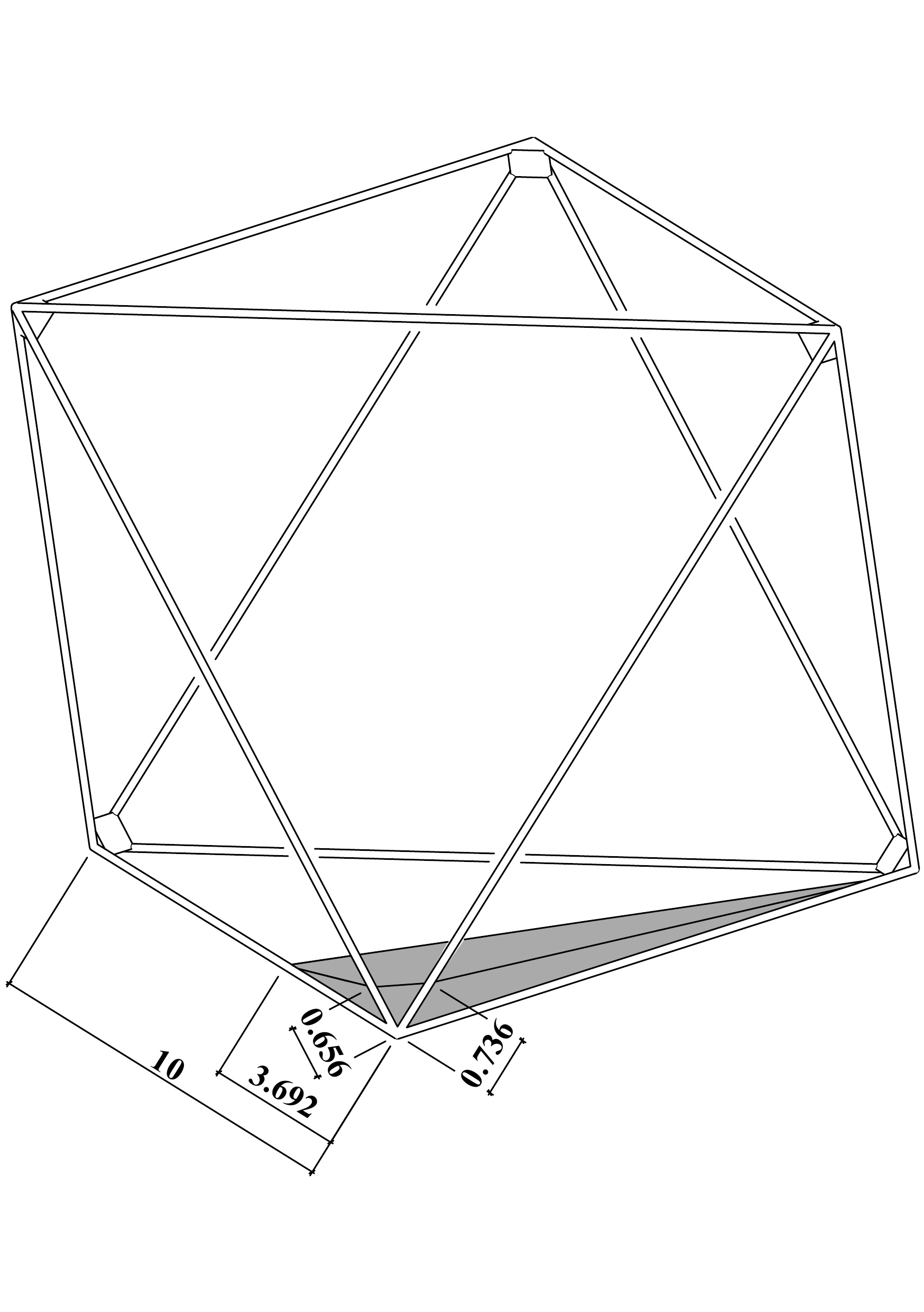}
        \caption{}
        \label{fig:octa_technical}
    \end{subfigure}
    \hfill
    \begin{subfigure}{0.48\textwidth}
        \centering
        \includegraphics[height=7cm]{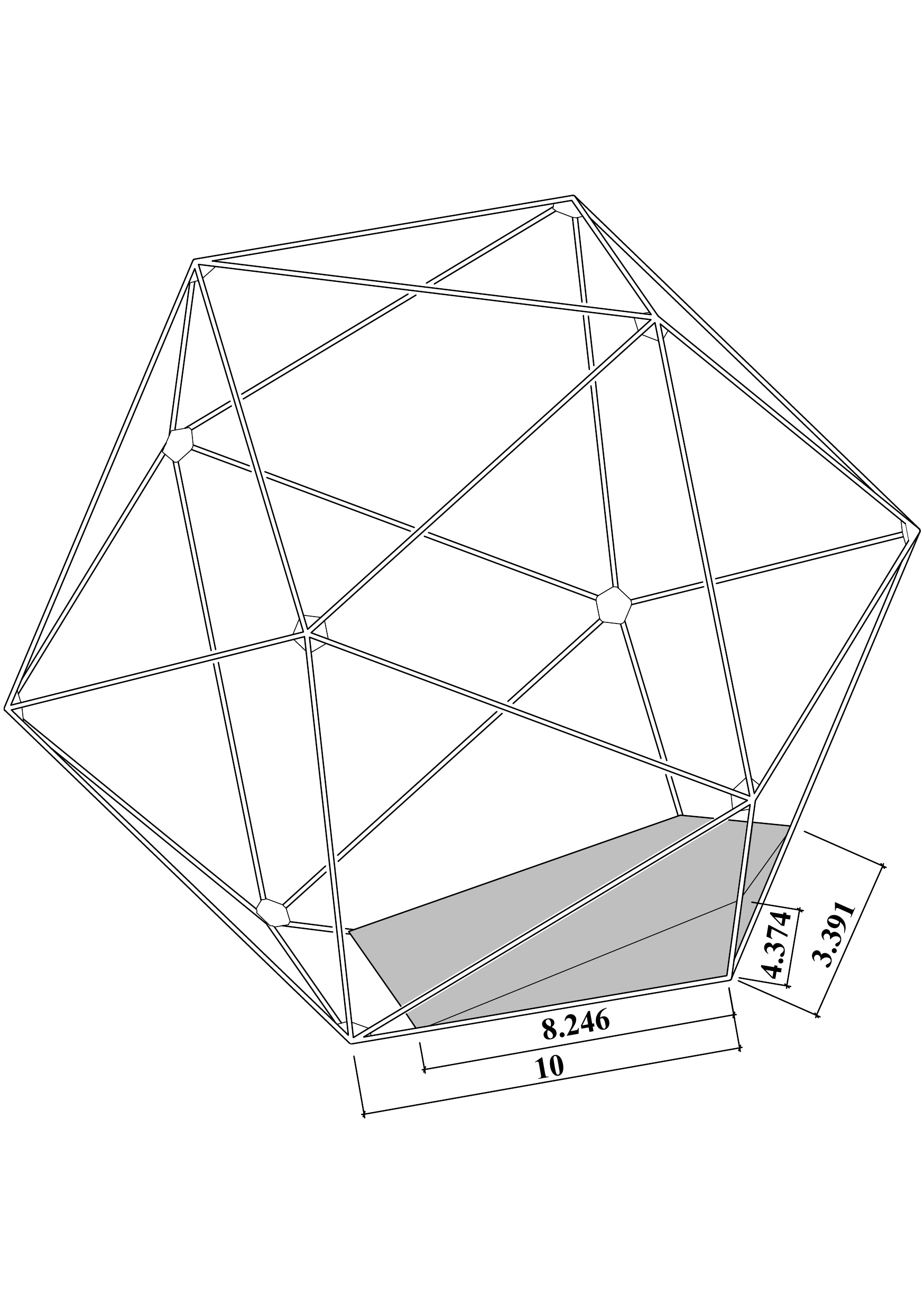}
        \caption{}
        \label{fig:icosa_technical}
    \end{subfigure}

    \caption{Monostable Platonic solid structures with 10 cm edge lengths. Both frames are made of pultruded carbon-fiber with density 1.36 g/cm$^3$. a) Image of the octahedron frame: tube with outer diameter 1 mm, inner diameter 0.5 mm, core: tungsten carbide with density 14.15 g/cm$^3$. b) Image of the icosahedron frame: 2 mm diameter rods, core: AlMgSi alloy with density 2.70 g/cm$^3$. c) Axonometric drawing of the octahedron frame. Density ratio $\mu^{\star}=4128$. d) Axonometric drawing of the icosahedron frame. Density ratio $\mu^{\star}=442$.}
    \label{fig:axonometries}
\end{figure}

In the current project we  computed numerically the minimal density ratio for two regular solids: the octahedron and the icosahedron as $\mu^{\star}_{octahedron}=4128$ and $\mu^{\star}_{icosahedron}=442$. In \cite{WCB} it is shown that $\mu^{\star}_{dodecahedron}=36660$ can be obtained analytically.  We found the $C$-level solutions for both the octahedron and the icosahedron: in Figure \ref{fig:axonometries} we demonstrate, with full description, the physical models.  In the next section we describe their rolling sequences under heavy damping. 

\clearpage

\section{Rolling sequences and tipping graphs}\label{sec:graph}

If a face $f$ of a convex polyhedron under gravity is in full contact with a supporting horizontal plane then the weight of the polyhedron exerts a moment with respect to all edges $e_i$ on the boundary of $f$. We denote these \emph{tipping moments} by $M_i(f)$ and observe that $M_i$ is a signed quantity: it is positive if it tends to press the face towards the support plane and it is negative if it tends to lift the face (while leaving the edge $e_i$ invariant).

\begin{figure}[p]
    \centering
    \begin{subfigure}{0.46\linewidth}
        \centering
        \includegraphics[width=\linewidth]{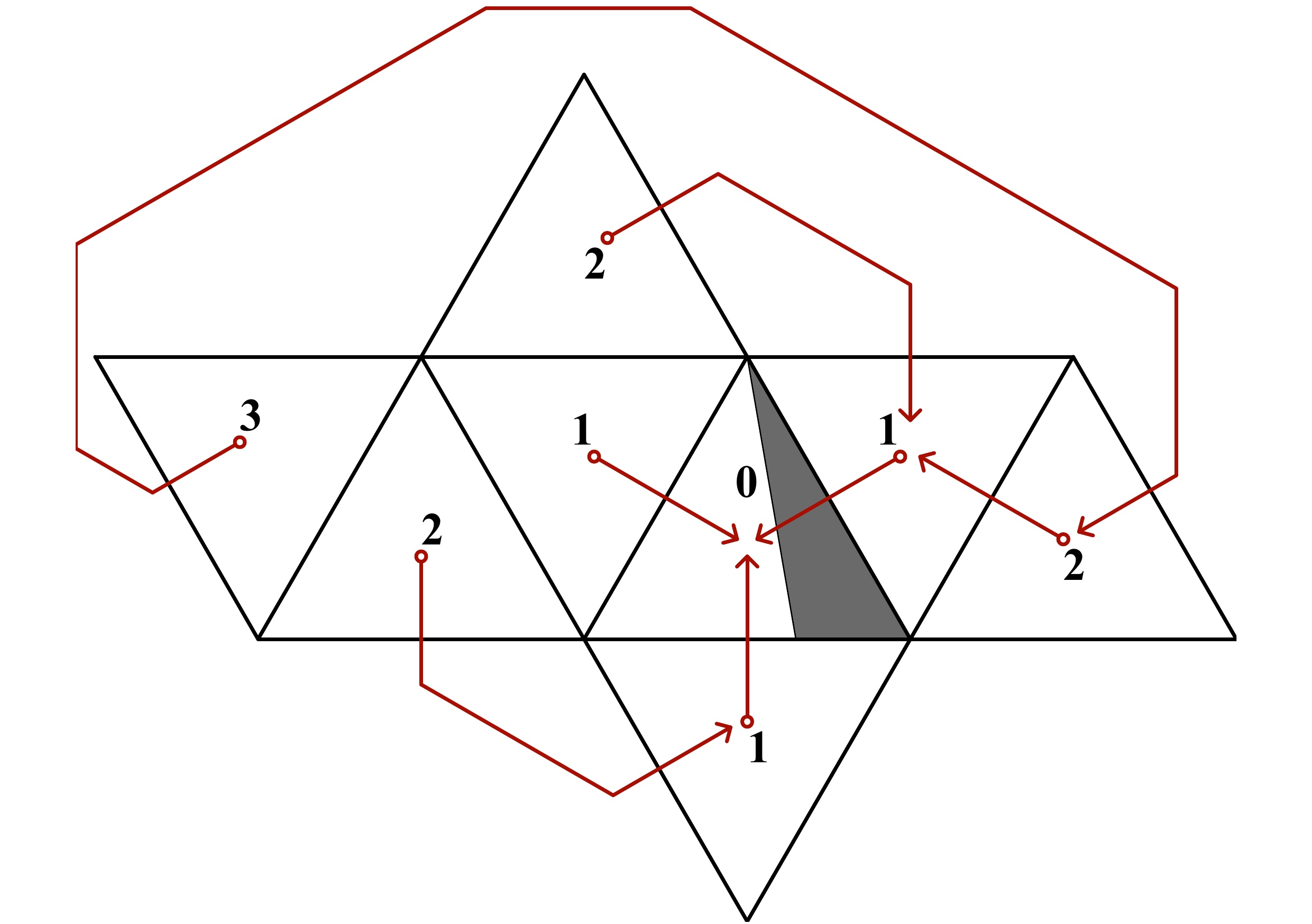}
        \caption{}
        \label{fig:octa_tipping}
    \end{subfigure}
    \hfill
    \begin{subfigure}{0.53\linewidth}
        \centering
        \includegraphics[width=\linewidth]{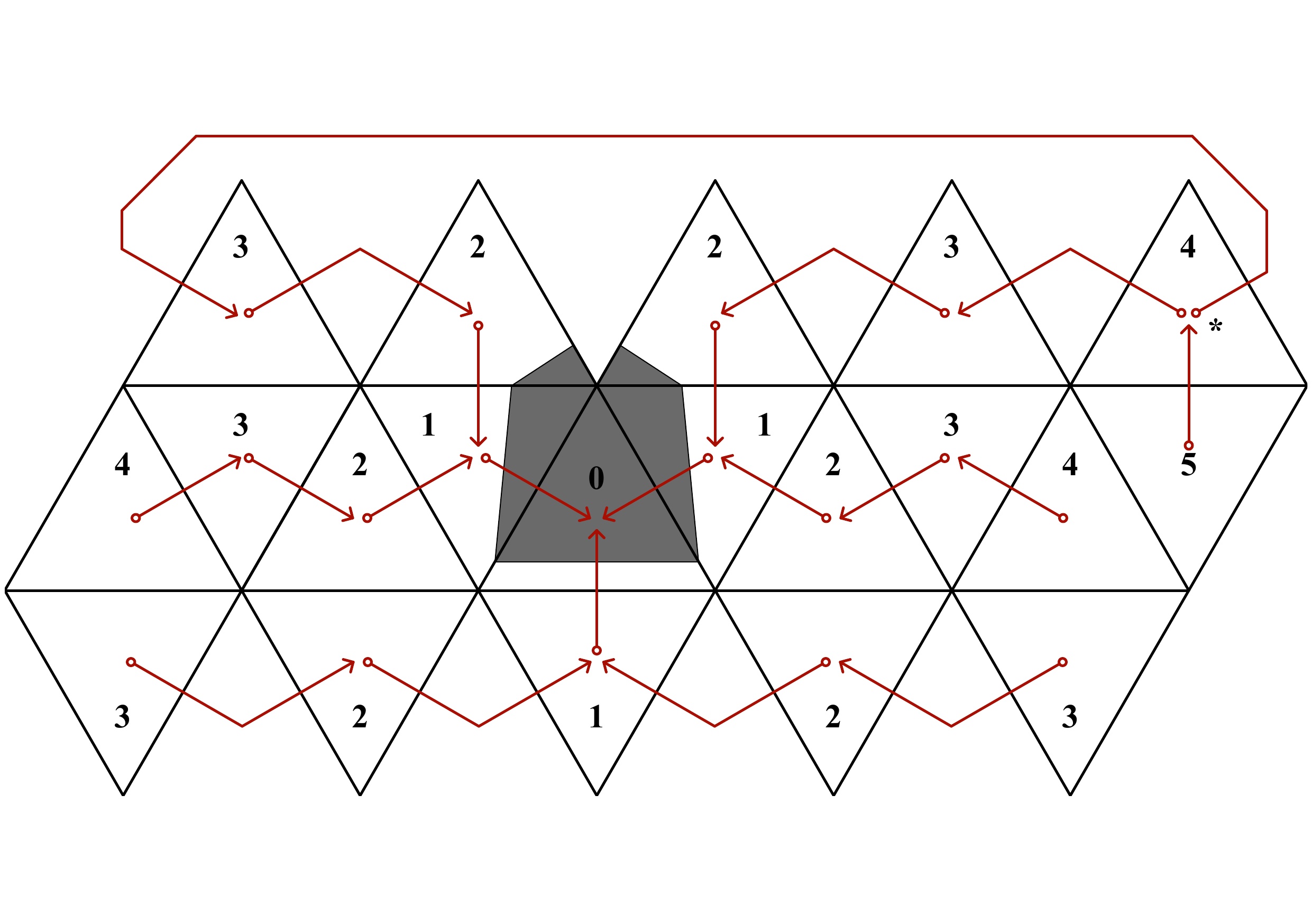}
        \caption{$\ast$: Unstable tipping: in both directions, due to the symmetry, the tipping moment is equal.}
        \label{fig:icosa_tipping}
    \end{subfigure}

    \caption{Tipping sequences of a) any monostable regular octahedron b) an optimally loaded monostable regular icosahedron. The numbers denote the number of tippings to the stable face.}
    \label{fig:tipping_graphs1}
\end{figure}

\begin{figure}[ht]
    \centering
    \begin{subfigure}{0.46\textwidth}
        \includegraphics[width=\linewidth]{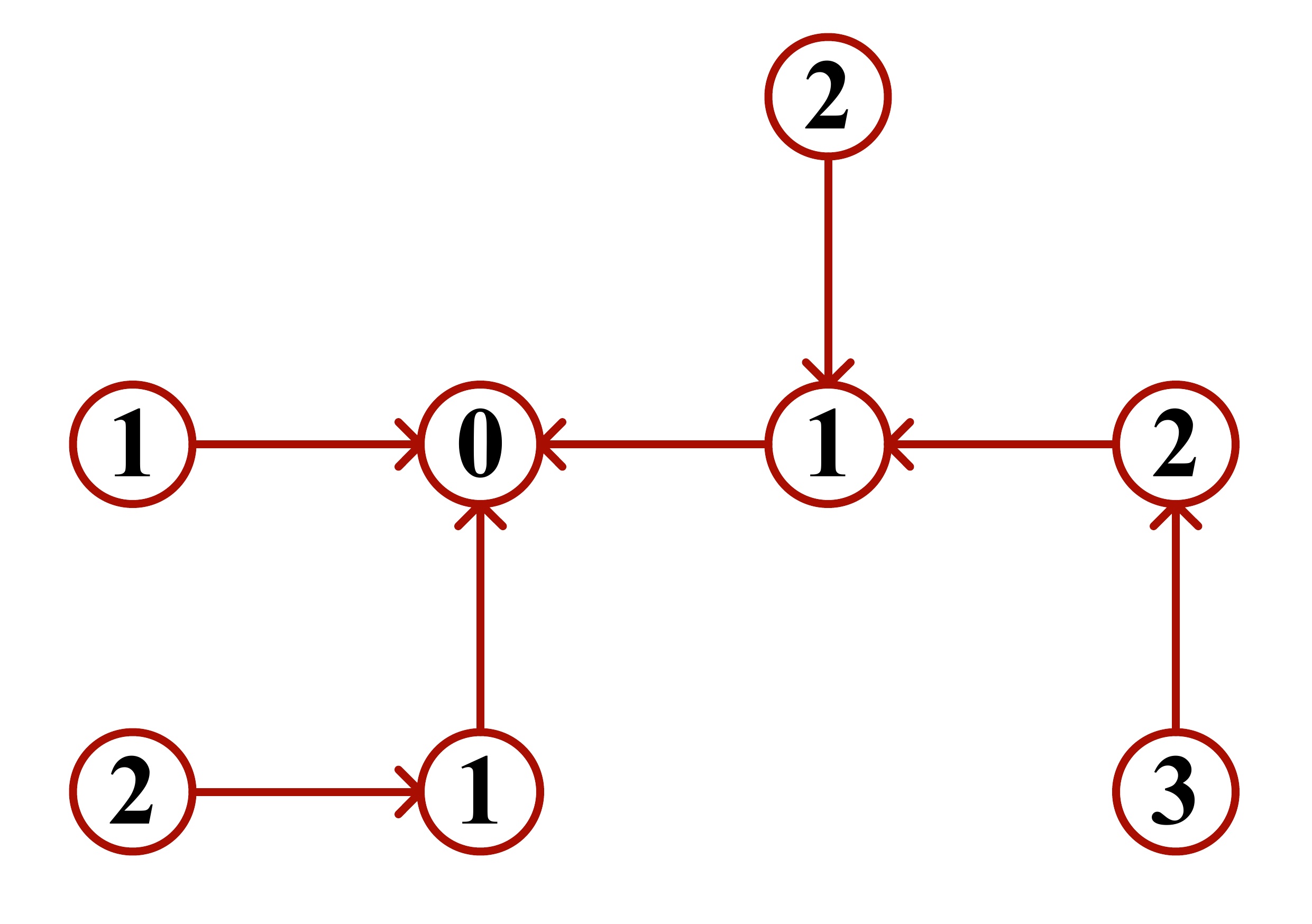}
        \caption{Octahedron}
        \label{fig:octa_tipping_abstract}
    \end{subfigure}
    \hfill
    \begin{subfigure}{0.53\textwidth}
        \includegraphics[width=\linewidth]{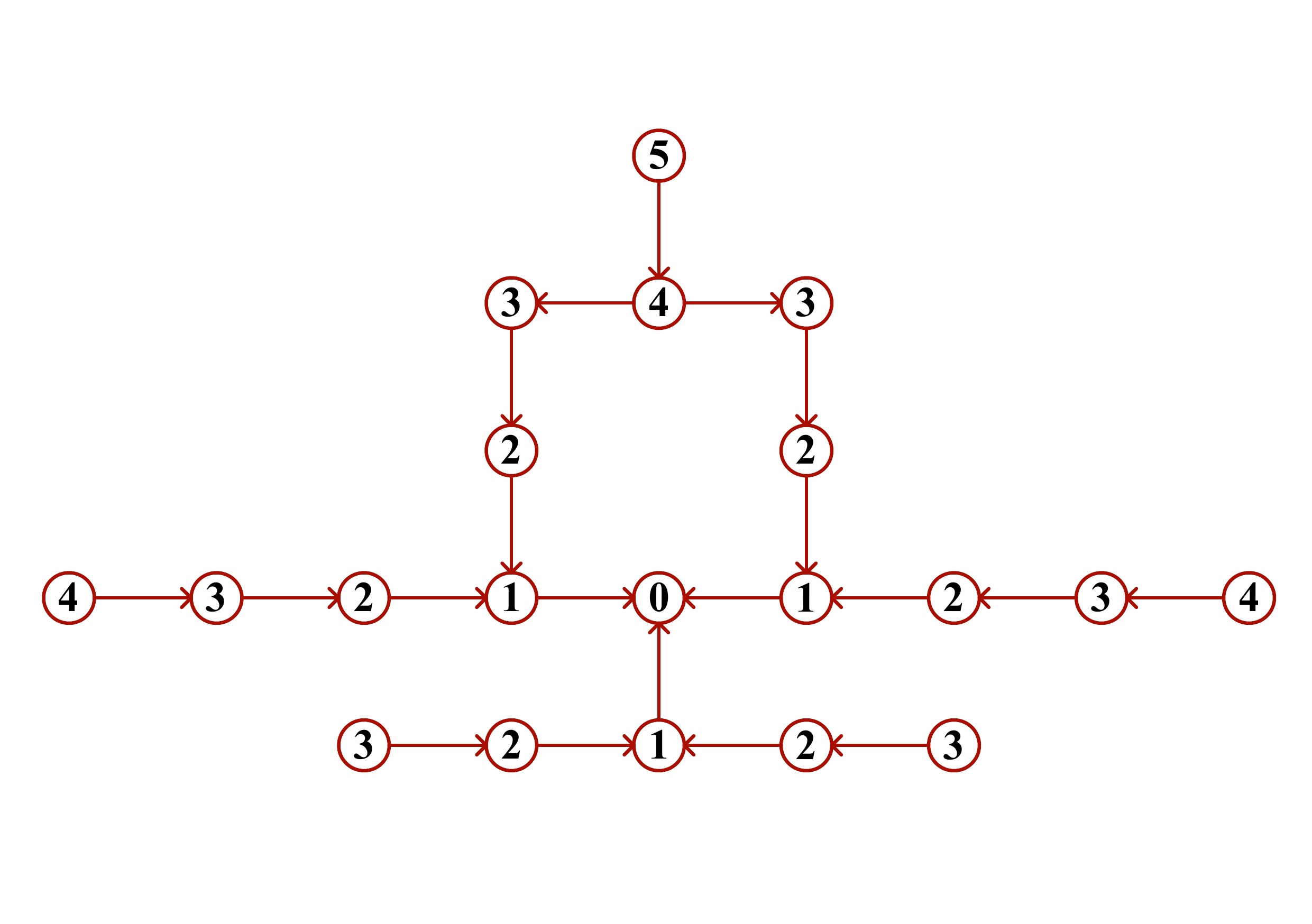}
        \caption{Icosahedron}
        \label{fig:icosa_tipping_abstract}
    \end{subfigure}

    \caption{Tipping graphs. Nodes correspond to faces and the distances from the monostable face is indicated.}
    \label{fig:tipping_graphs2}
\end{figure}

If all tipping moments $M_i(f)$ are positive then $f$ carries a stable equilibrium and the polyhedron is at rest on $f$ and we call $f$ a \emph{stable face}. If the face $f$ has a unique edge $e_i$ for which $M_i(f)<0$ then we call $f$ a \emph{simple choice} face because the tipping step associated with face $f$ is well defined. If there are several edges with $M_i(f)<0$ then we call $f$ a \emph{multiple choice} face. In this case the actual tipping step will most often be determined by dynamical effects which we ignore in this description. We assume that under heavy damping and suitable initial conditions \emph{any} tipping event associated with $M_i(f)<0$ can take place. In this spirit, we call all tipping events associated with $M_i(f)<0$ \emph{potential tipping events}. We construct the tipping graph for the monostable Platonic models based on these principles: the nodes of the tipping graph are the faces, edges denote potential tipping events. Figures \ref{fig:tipping_graphs1} and \ref{fig:tipping_graphs2} illustrate two geometric representations of the tipping graphs of the monostable octahedron and the monostable icosahedron models. The actual (heavily damped) motion of the models is shown in videos: video \cite{video_octa} shows all tipping paths for the octahedron, picking every non-equilibrium face as initial condition. Video \cite{video_icosa} shows the 3 combinatorially different tipping paths for the icosahedron, and therefore every combinatorially different tipping event, in a controlled movement. We also show the dynamical behaviour of the icosahedron (without any damping) in videos \cite{video_icosa_bamm}, \cite{video_icosa_bamm_slow}.

\begin{rem}
In principle, the tipping graph of a $B$-level (geometric) and $C$-level (physical) solution may differ, even if the $C$-level solution is based on the given $B$-level geometric solution. In the physical construction the location of the centre of mass necessarily differs from the geometric design. Even if these deviations do not result in additional stable equilibria, they may result in a different tipping sequence. However in the 2 discussed cases the physically observed tipping graphs agree with the ones computed for the geometric models.
\end{rem}

\begin{rem}
We also note that the tipping graphs illustrated here may not be unique, for example, monostable icosahedra with different tipping graphs may exist. Indeed, in the case of the monostable tetrahedron \textit{Bille} \cite{Almadi2026}, the physical model ($C$-level solution) has a tipping sequence $b \rightarrow a \rightarrow d \leftarrow c$, however, we know that $B$-level (geometric) solutions with a sequence $b \rightarrow a \rightarrow d \rightarrow c$ also exist but we are not aware of any realistic way to turn them into a $C$-level solution. In the current paper we only show the tipping graphs of the $C$-level, physical solutions.
\label{rem:tipping}
\end{rem}

\clearpage

\section*{Acknowledgement}
The authors highly appreciate comments from Robert Dawson. Both authors acknowledge support of the NKFIH Hungarian Research Fund grant 149429. GA: This research has been supported by the program EK\"OP-25-3 by ITM and NKFIH. The gift representing the Albrecht Science Fellowship is gratefully appreciated.

\end{document}